\documentclass[11pt]{amsart}

\usepackage[T1]{fontenc}
\usepackage[utf8]{inputenc}
\usepackage{lmodern}
\usepackage{microtype}
\usepackage{amsmath,amssymb,mathtools}
\usepackage{enumitem}
\usepackage[hypertexnames=false,hidelinks]{hyperref}

\newtheorem{theorem}{Theorem}[section]
\newtheorem{proposition}[theorem]{Proposition}
\newtheorem{lemma}[theorem]{Lemma}

\theoremstyle{definition}

\theoremstyle{remark}

\newcommand{\R}{\mathbb{R}}
\newcommand{\C}{\mathbb{C}}
\newcommand{\Hh}{\mathbb{H}}
\newcommand{\Oo}{\mathbb{O}}
\newcommand{\norm}[1]{\left\lVert #1\right\rVert}
\newcommand{\abs}[1]{\left\lvert #1\right\rvert}
\newcommand{\spn}{\operatorname{lin}}

\newcommand{\assoc}[3]{(#1,#2,#3)}
\newcommand{\comm}[2]{[#1,#2]}
\newcommand{\spec}{\operatorname{sp}}
\newcommand{\BL}{\mathit{BL}}
\newcommand{\cl}{\mathcal{C}}

\allowdisplaybreaks
\title[Third-power associative absolute-valued algebras]
  {Third-Power Associative Absolute-Valued Real Algebras
   Are Finite-Dimensional}
\author{Mar\'ia Isabel Ram\'irez \'Alvarez}
\thanks{ORCID: \href{https://orcid.org/0000-0003-1078-6767}{0000-0003-1078-6767}}
\address{Departamento de Matem\'aticas, Universidad de Almer\'ia,
  04120 Almer\'ia, Spain}
\email{mramirez@ual.es}

\hypersetup{
  pdftitle={Third-Power Associative Absolute-Valued Real Algebras Are Finite-Dimensional},
  pdfauthor={María Isabel Ramírez Álvarez},
  pdfsubject={Finite-dimensionality of nonassociative absolute-valued algebras},
  pdfkeywords={absolute-valued algebra, third-power associativity,
    nonassociative algebra, spectral rigidity, Lean 4}}

\begin{document}

\begin{abstract}
We prove that every third-power associative absolute-valued real algebra
is finite-dimensional, resolving the unrestricted finite-dimensionality
problem and completing the classification of these algebras.
\end{abstract}

\maketitle

\section{Introduction}

An \emph{absolute-valued real algebra} is a nonzero real normed vector space $A$
equipped with a bilinear multiplication satisfying
\begin{equation}\label{eq:absolute-norm}
  \norm{xy}=\norm{x}\norm{y}
  \qquad (x,y\in A).
\end{equation}
No associativity is part of this definition.  In this paper we impose only
\emph{third-power associativity} (in short TPA)
\begin{equation}\label{eq:tpa}
  x(xx)=(xx)x
  \qquad (x\in A).
\end{equation}
Thus every product used below retains its displayed parenthesization.

The main result is the following.

\begin{theorem}\label{thm:main}
Let $A$ be an absolute-valued real algebra satisfying
\eqref{eq:tpa}.  Then $A$ is finite-dimensional.  More precisely,
\[
  \dim_{\R}A\in\{1,2,4,8\}.
\]
\end{theorem}

The result belongs to a line of questions in which a weak algebraic
identity is asked to recover the finite-dimensional restrictions familiar
from composition algebras.  Hurwitz's theorem on composition of quadratic
forms is the classical source of the dimensions $1,2,4,8$
\cite{Hurwitz1898}.  Albert brought nonassociative absolute-valued real
algebras into a systematic finite-dimensional theory
\cite{Albert1947,Albert1949,Albert1949Correction}, while Kaplansky clarified
the role of a unit
and a composable nonsingular quadratic form \cite{Kaplansky1953}.
Wright treated division absolute-valued algebras \cite{Wright1953}; Urbanik
and Wright then proved, without assuming finite dimension or completeness, that
every unital absolute-valued real algebra is one of
$\R,\C,\Hh,\Oo$ \cite[Theorem~1]{UrbanikWright1960}.

The TPA problem developed along a different axis.
El-Mallah and Micali obtained finiteness under flexibility, or, in the TPA
setting, from the existence of a nonzero central element
\cite{ElMallahMicali1981}, and El-Mallah treated the pre-Hilbert and
finite-dimensional TPA cases
\cite{ElMallah1983,ElMallah1987}.  Algebraicity was later shown to imply
finite dimension for an arbitrary real absolute-valued algebra
\cite{KaidiRamirezRodriguez1997}.  Rodr\'iguez Palacios explicitly recorded
the unrestricted TPA finiteness question as open
\cite[p.~117]{RodriguezPalacios2004}.  Chandid and Rochdi subsequently
organized the
known bridge hypotheses into an equivalence theorem
\cite{ChandidRochdi2008}.  Cuenca Mira described the general determination of
TPA absolute-valued algebras as still open in 2014
\cite[p.~471]{CuencaMira2014}.  The finite-dimensionality question is also
recorded in Cabrera Garc\'ia and Rodr\'iguez Palacios's monograph
\cite[p.~280]{CabreraRodriguez2014}, and Diaby, Diankha, and Rochdi repeated the
exact finite-dimensionality question in 2016
\cite[p.~438]{DiabyDiankhaRochdi2016}.
Later work obtained classifications from additional hypotheses on
idempotents, flexibility, or distinguished elements
\cite{CuencaMira2017Structure,CuencaMira2017Pairwise,
AmarCabreraDiouf2025,DioufEtAl2026}.
For a fuller historical account of absolute-valued algebras, see
\cite[Sections~2.6.3, 2.7.4, and~2.8.6]{CabreraRodriguez2014}.

The unit hypothesis in the 1960 theorem is substantive.  Urbanik and Wright
construct an infinite-dimensional, nonunital absolute-valued algebra on a
real Hilbert space \cite[pp.~861--862]{UrbanikWright1960}.  Their example is
not asserted to satisfy TPA, but it shows that the norm identity alone cannot
force finite dimension.  Conversely, TPA immediately supplies only the
operator relation \eqref{eq:DW-zero}; it does not make $e$ a unit and does not
identify the two parenthesizations in \eqref{eq:operator-parentheses}.

Viewed in this order, the published results form a sequence of bridge
hypotheses: inner-product geometry, algebraicity, flexibility, or special
behavior of idempotents each leads to finite-dimensional classification.
The present argument derives the needed bridge directly from the TPA
identity.  More
precisely, it proves that every nonzero idempotent has mutually inverse left
and right multiplication operators, which is exactly enough to change the
product without changing the normed vector space and to invoke the unital
theorem.

The proof establishes the passage from TPA alone to a unital isotope.  Its
three stages are:
\begin{enumerate}[label=\textup{(\roman*)},leftmargin=2.4em]
  \item local Euclidean geometry forces an exact involution on the
  commutant of a nonzero idempotent;
  \item the quotient by that commutant is rigid because it carries two
  isometries whose sum is the identity;
  \item the quotient identity lifts to $L_eR_e=R_eL_e=I$, after which a
  unital isotope is available.
\end{enumerate}
We use the standard geometric, idempotent, and spectral results in
\cite{CabreraRodriguez2014}, the Taylor complexification of a real Banach
space, bilateral Gelfand rigidity \cite[Theorem~5.6]{Ronnefarth1997}, and
the unital classification \cite[Theorem~1]{UrbanikWright1960}.
The commutant, quotient, and lifting arguments are given in detail.

\section{Preliminaries and the historical bridge hypotheses}

For $x,y,z\in A$, write
\[
  \assoc{x}{y}{z}=(xy)z-x(yz),
  \qquad
  \comm{x}{y}=xy-yx,
\]
and let $L_a(x)=ax$ and $R_a(x)=xa$.  Formula
\eqref{eq:absolute-norm} has three immediate consequences:
\begin{equation}\label{eq:elementary-norm-facts}
  xy=0\Longrightarrow x=0\text{ or }y=0,
  \quad
  \norm{L_a(x)}=\norm{a}\norm{x},
  \quad
  \norm{R_a(x)}=\norm{a}\norm{x}.
\end{equation}
In particular, $L_a$ and $R_a$ are injective when $a\ne0$.  A nonzero
idempotent $e$ has norm one, since
$\norm e=\norm{e^2}=\norm e^2$.
The multiplication is jointly continuous, since its bilinear operator norm is
at most one by \eqref{eq:absolute-norm}.  In particular, $y\mapsto y^2$ is
continuous.

We follow the notation of \cite{CabreraRodriguez2014}: $\spn S$ denotes
the real linear span of a subset $S$ of a real vector space, $\BL(X)$ the
normed algebra of all bounded linear operators on a normed space $X$, and
$\spec(T)$ the spectrum of an operator $T$ on a complex Banach space.

We shall repeatedly use the following consequence of the first
linearization of \eqref{eq:tpa}.

\begin{lemma}[Linearized TPA]\label{lem:polarization}
For all $x,y\in A$,
\begin{equation}\label{eq:first-polarization}
  \comm{x^2}{y}+\comm{xy+yx}{x}=0.
\end{equation}
If $e^2=e$ and
\[
  D_e=L_e-R_e,
  \qquad W_e=I-L_e-R_e,
\]
then
\begin{equation}\label{eq:DW-zero}
  D_eW_e=0.
\end{equation}
\end{lemma}

\begin{proof}
Expand \eqref{eq:tpa} at $x+t y$ and equate the coefficient of $t$.
The resulting identity is
\[
  \assoc{y}{x}{x}+\assoc{x}{y}{x}+\assoc{x}{x}{y}=0,
\]
which rearranges to \eqref{eq:first-polarization}.  Substituting $x=e$
and using $e^2=e$ gives
\[
  (L_e-R_e)(I-L_e-R_e)=0.
\]
No products in $A$ are reassociated in this calculation.
\end{proof}

The geometric ingredient is the following consequence of the
Urbanik--Wright lemma \cite[Lemma~1]{UrbanikWright1960}, based on
Schoenberg's inner-product criterion \cite{Schoenberg1952}.  It is
explicitly noted in \cite[p.~280, after Proposition~2.8.85]{CabreraRodriguez2014},
with a reference to Theorem~2.6.41 there.  In particular, the commuting
linear subspace need not be closed under multiplication.

\begin{theorem}[Commuting geometry]\label{thm:commuting-geometry}
If $S\subseteq A$ consists of pairwise commuting elements, then the norm on
$\spn S$ is induced by a real inner product.  In particular, if $x$ and
$y$ commute, their span satisfies the parallelogram identity.
\end{theorem}

Whenever this theorem applies, we use Euclidean notation such as
$x\perp y$.  Two elementary consequences will be used without further
comment: for commuting norm-one vectors $u,v$,
\begin{equation}\label{eq:euclidean-tests}
  \norm{u+v}=\norm{u-v}\Longleftrightarrow u\perp v,
  \qquad
  \norm{u-v}=2\Longrightarrow v=-u.
\end{equation}
These statements concern only the inner-product subspace generated by the displayed
commuting vectors, not the ambient normed space.

\section{Idempotents and their commutants}

The following consequence of
\cite[Proposition~2.8.85]{CabreraRodriguez2014} supplies the idempotent
needed below, without assuming algebraicity, completeness, or finite
dimension.

\begin{proposition}[Existence of idempotents]\label{prop:idempotent-exists}
If $A$ contains a two-dimensional real subspace, then $A$ contains a
nonzero idempotent.
\end{proposition}

Fix from now on a nonzero idempotent $e$, and define its commutant
\[
  \cl(e)=\{x\in A:ex=xe\}=\ker(L_e-R_e).
\]
It is a closed linear subspace because $L_e-R_e$ is continuous.  Equation
\eqref{eq:DW-zero} gives the fundamental inclusion
\begin{equation}\label{eq:W-range}
  W_e(A)\subseteq\cl(e).
\end{equation}

The next two lemmas contain the local algebraic work.  They are stated
separately so that every use of Euclidean geometry can be checked inside a
commuting subspace.

\begin{lemma}[Facial rigidity]\label{lem:facial-rigidity}
Let $a,b$ be nonzero idempotents.  If $\norm{a+b}=2$, then $a=b$.
\end{lemma}

\begin{proof}
If $a$ and $b$ commute, apply \eqref{eq:euclidean-tests} to the norm-one
vectors $a,-b$ in $\spn\{a,b\}$: since $\norm{a-(-b)}=2$, it follows
that $-b=-a$ and hence $a=b$.

Suppose now that $a$ and $b$ do not commute.
Put $h=a+b$ and $s=ab+ba$.  Then $h^2=h+s$.  TPA applied to $h$ gives
$h(h+s)=(h+s)h$, whence $hs=sh$.  Moreover,
\[
  4=\norm{a+b}^2=\norm h^2=\norm{h^2}=\norm{h+s}
  \le \norm h+\norm s\le2+2.
\]
Thus equality holds throughout, $\norm h=\norm s=2$, and equality in the
triangle inequality occurs in the inner-product subspace $\spn\{h,s\}$.
Thus $h=\lambda s$ for some $\lambda>0$.  Their equal norms give
$\lambda=1$, so $h=s$.  Bilinearity now gives
\[
  (a-b)^2=a+b-ab-ba=h-s=0.
\]
The absence of zero divisors in \eqref{eq:elementary-norm-facts} implies
$a=b$.
\end{proof}

\begin{lemma}[Orthogonal square]\label{lem:orthogonal-square}
Suppose $e^2=e\ne0$, $\norm z=1$, $ez=ze$, and $e\perp z$ in their
commuting Euclidean plane.  Then
\[
  z^2=-e.
\]
\end{lemma}

\begin{proof}
Set $q=z^2$.  Then $\norm e=\norm z=\norm q=1$.  Orthogonality and
commutation give
\[
  (e+z)(e-z)=e-q,
  \qquad
  \norm{e-q}=\norm{e+z}\norm{e-z}=2.
\]
By Hahn--Banach, choose a real functional $f\in A^*$ such that
$\norm f=1$ and $f(e-q)=2$.  Since $\abs{f(e)}\le1$,
$\abs{f(q)}\le1$, and $f(e)-f(q)=2$, necessarily
\begin{equation}\label{eq:support-values}
  f(e)=1,
  \qquad f(q)=-1.
\end{equation}
The restriction of $f$ to the Hilbert space $\spn\{e,z\}$ has norm
exactly one, since $f(e)=1$.  By the Riesz representation theorem there
is a norm-one vector $v$ in this space with $f(x)=\langle x,v\rangle$.
The equality $\langle e,v\rangle=1=\norm e\norm v$ in
Cauchy--Schwarz forces $v=e$.  Thus $f(z)=\langle z,e\rangle=0$.

TPA gives $zq=qz$.  On the Hilbert space $\spn\{-q,z\}$, the restriction
of $f$ also has norm one because $f(-q)=1$.  Its norm-one Riesz vector $w$
satisfies $\langle -q,w\rangle=1$, so the same equality argument gives
$w=-q$.  Consequently $0=f(z)=\langle z,-q\rangle$ and $z\perp q$.
Hence
\[
  (z-q)(z+q)=q-q^2,
  \qquad
  \norm{q-q^2}=2.
\]
The two norm-one vectors $q,q^2$ commute by TPA, and so
\eqref{eq:euclidean-tests} gives $q^2=-q$.  Thus $-q$ is a nonzero
idempotent.  Finally,
$\norm{e+(-q)}=\norm{e-q}=2$, and Lemma~\ref{lem:facial-rigidity} yields
$e=-q$.  Therefore $q=-e$.
\end{proof}

\begin{lemma}[Local sign]\label{lem:local-sign}
If
\[
  e^2=e\ne0,
  \qquad y^2=-e,
\]
then $ey=y$ or $ey=-y$.
\end{lemma}

\begin{proof}
Third-power associativity already implies commutation:
\[
  ey=(-y^2)y=-(y^2y)=-(yy^2)=y(-y^2)=ye.
\]
The norm law gives $\norm e=\norm y=1$.  Put $z=ey$.  Then $\norm z=1$.
Apply \eqref{eq:first-polarization} first with $(x,y)=(e,y)$ and then with
$(x,y)=(y,e)$.  Using $e^2=e$, $y^2=-e$, $ey=ye$, and $z=ey$, the two
identities reduce to
\[
  \comm{2z}{e}=0,
  \qquad
  \comm{2z}{y}=0.
\]
Thus $e$ commutes with $z$, and $y$ commutes with $z$.

The explicitly parenthesized products
\[
  e(e+y)=e+z,
  \qquad
  y(e+y)=z-e
\]
and the absolute norm law imply
\[
  \norm{e+z}=\norm{e(e+y)}=\norm{e+y}
  =\norm{y(e+y)}=\norm{z-e}.
\]
Since $e$ and $z$ commute, \eqref{eq:euclidean-tests} gives $e\perp z$.
Lemma~\ref{lem:orthogonal-square} gives $z^2=-e=y^2$.
Since $y$ and $z$ commute,
\[
  (y-z)(y+z)=y^2-z^2=0.
\]
There are no zero divisors; hence $z=y$ or $z=-y$.
\end{proof}

We can now extract exactly the part of the commutant normal form needed by
the quotient argument.

\begin{proposition}[Involutivity on the commutant]
\label{prop:commutant-involutive}
For every $c\in\cl(e)$,
\begin{equation}\label{eq:commutant-involutive}
  e(ec)=(ce)e=c.
\end{equation}
Consequently $L_e$ and $R_e$ map $\cl(e)$ onto itself and their restrictions
to $\cl(e)$ are involutive isometries.
\end{proposition}

\begin{proof}
Let $c\in\cl(e)$.  If $c\in\R e$, \eqref{eq:commutant-involutive}
is immediate.  Otherwise the Hilbert space $\spn\{e,c\}$ contains a
norm-one vector $u\perp e$ such that
\[
  c=\alpha e+\beta u,
  \qquad \alpha,\beta\in\R,\quad \beta\ne0.
\]
Since $u=\beta^{-1}(c-\alpha e)$, we have $u\in\cl(e)$.
Lemma~\ref{lem:orthogonal-square} gives $u^2=-e$, and
Lemma~\ref{lem:local-sign} gives $eu=\pm u$.  Thus $e(eu)=u$ and
\[
  e(ec)=e\bigl(e(\alpha e+\beta u)\bigr)
       =\alpha e+\beta e(eu)=\alpha e+\beta u=c.
\]

It remains to track the other parenthesization.  Equation
\eqref{eq:first-polarization}, applied with $x=e$ and $y=c$, shows that
$ec$ commutes with $e$.  Thus $L_e$ preserves $\cl(e)$; on this subspace
$L_e=R_e$.  It follows that
\[
  (ce)e=R_eL_e(c)=L_e^2(c)=c.
\]
The same identities show that both restrictions square to the identity,
and hence are onto.  They are isometries because $\norm e=1$.
\end{proof}

\section{The quotient by the commutant}

Let
\[
  X=A/\cl(e)
\]
with its quotient norm.  Since $\cl(e)$ is closed, this is a normed real
space.  Proposition~\ref{prop:commutant-involutive} makes the following
construction exact rather than merely contractive.

\begin{proposition}[Complementary quotient isometries]
\label{prop:quotient-isometries}
The formulas
\[
  U(x+\cl(e))=ex+\cl(e),
  \qquad
  V(x+\cl(e))=xe+\cl(e)
\]
define linear isometric embeddings of $X$ into itself, and
\begin{equation}\label{eq:quotient-sum}
  U+V=I_X.
\end{equation}
\end{proposition}

\begin{proof}
Both $L_e$ and $R_e$ preserve $\cl(e)$.  If $x-y\in\cl(e)$, then
\[
  ex-ey=e(x-y)\in\cl(e),
  \qquad xe-ye=(x-y)e\in\cl(e),
\]
so $U$ and $V$ are well defined.
For $F=L_e$ or $F=R_e$, Proposition~\ref{prop:commutant-involutive} gives
$F(\cl(e))=\cl(e)$, while $F$ is an isometry on $A$.  Therefore
\begin{align*}
  \norm{F(x)+\cl(e)}
   &=\inf_{c\in\cl(e)}\norm{F(x)-c} \\
   &=\inf_{d\in\cl(e)}\norm{F(x-d)}
     =\inf_{d\in\cl(e)}\norm{x-d}
     =\norm{x+\cl(e)}.
\end{align*}
Finally, \eqref{eq:W-range} says $x-ex-xe\in\cl(e)$ for every $x\in A$.
Hence
\[
  x+\cl(e)=(ex+\cl(e))+(xe+\cl(e)),
\]
which gives \eqref{eq:quotient-sum} on every coset.
\end{proof}

The operator theorem below is the analytic core of the proof.  Notice that
the original space is real and need not be complete.

\begin{theorem}[Complementary-isometry rigidity]
\label{thm:complementary-isometries}
Let $X$ be a real normed space and let $T\colon X\to X$ be linear.  If both
$T$ and $I-T$ are isometric embeddings, then
\begin{equation}\label{eq:operator-quadratic}
  T(I-T)=I,
  \qquad\text{equivalently}\qquad
  T^2-T+I=0.
\end{equation}
\end{theorem}

We divide its proof into two standard spectral lemmas and the final
argument.  This also specifies the completion and complexification being
used.

\begin{lemma}[Boundary approximate eigenvectors]
\label{lem:boundary-approximate}
Let $E$ be a nonzero complex Banach space, let $S\in\BL(E)$, and let
$\lambda\in\partial\spec(S)$.  For every $\varepsilon>0$ there is a norm-one
vector $x\in E$ such that
\[
  \norm{(S-\lambda I)(x)}<\varepsilon.
\]
\end{lemma}

\begin{proof}
By \cite[Corollary~1.1.91]{CabreraRodriguez2014}, $S-\lambda I$ is a
joint topological divisor of zero in $\BL(E)$.  Proposition~1.1.94(i)
of the same reference implies that $S-\lambda I$ is not bounded below.
Thus $\inf_{\norm x=1}\norm{(S-\lambda I)(x)}=0$, as required.
\end{proof}

\begin{lemma}[Finite boundary]\label{lem:finite-boundary}
If a nonempty compact subset $K\subseteq\C$ has finite boundary, then it
has empty interior, and consequently $K=\partial K$.
\end{lemma}

\begin{proof}
Suppose that $a\in\operatorname{int}K$, and choose $r>0$ with
$\overline B(a,r)\subseteq K$.  For each modulus-one complex number $u$, compactness
and boundedness give a largest $t_u\ge r$ such that $a+t_u u\in K$.
The point $a+t_u u$ belongs to $K$ and is approached from outside $K$ by
points farther along the same ray, hence it lies in $\partial K$.  Distinct
directions give distinct boundary points, contradicting finiteness of
$\partial K$.  Thus the interior is empty.  A closed set is the disjoint
union of its interior and its boundary, so $K=\partial K$.
\end{proof}

\begin{proof}[Proof of Theorem~\ref{thm:complementary-isometries}]
The result is immediate when $X=0$.  Otherwise extend $T$ and $I-T$ by
continuity to the real Banach completion $\widehat X$; the extensions remain
isometries and still sum to the identity.  Indeed, the extension of $I-T$ is
$I-\widehat T$ by uniqueness of continuous extension from the dense copy of
$X$.

We use the Taylor complexification $E=\widehat X\oplus i\widehat X$,
with its usual complex vector-space structure and norm
\begin{equation}\label{eq:taylor-norm}
  \norm{x+iy}_{\mathrm c}
  =\sup_{\theta\in\R}
     \norm{x\cos\theta-y\sin\theta}.
\end{equation}
This is a standard complexification norm; see
\cite[Section~2, Proposition~3]{MunozSarantopoulosTonge1999}.  The bounds
$\max\{\norm x,\norm y\}\le\norm{x+iy}_{\mathrm c}\le\norm x+\norm y$
show that $E$ is complete.  For any real-linear isometric embedding $S$,
its complexification $S_{\C}(x+iy)=S(x)+iS(y)$ preserves each norm under the
supremum in \eqref{eq:taylor-norm}, so it is again an isometric embedding.
We may therefore regard $T$ and $I-T$ as isometries on the complex Banach
space $E$.

Let $\lambda\in\partial\spec(T)$.  By
Lemma~\ref{lem:boundary-approximate}, there are norm-one vectors $x_n$ with
$(T-\lambda I)(x_n)\to0$.  Since $T$ is an isometry,
\[
  \bigl|1-\abs\lambda\bigr|
  =\bigl|\norm{T(x_n)}-\norm{\lambda x_n}\bigr|
  \le\norm{(T-\lambda I)(x_n)}\longrightarrow0.
\]
Thus $\abs\lambda=1$.  Also
$((I-T)-(1-\lambda)I)(x_n)=-(T-\lambda I)(x_n)$; applying the same estimate
to the isometry $I-T$ gives $\abs{1-\lambda}=1$.  Hence
\[
  \lambda\overline\lambda=1,
  \qquad
  \lambda+\overline\lambda=1,
\]
and consequently
\begin{equation}\label{eq:q-boundary}
  q(\lambda):=\lambda^2-\lambda+1
  =\lambda(\lambda-1+\overline\lambda)=0.
\end{equation}
Thus the boundary of the spectrum is contained in the zero set of a
quadratic polynomial and is finite.  The spectrum of a bounded operator on
a nonzero complex Banach space is a nonempty compact set.  By
Lemma~\ref{lem:finite-boundary}, it equals its boundary, so
$q=0$ throughout $\spec(T)$.

Set $P=T(I-T)$ in the associative unital Banach algebra
$\BL(E)$.  Polynomial spectral mapping and
\eqref{eq:q-boundary} give
\[
  \spec(P)
  =\{\lambda(1-\lambda):\lambda\in\spec(T)\}
  =\{1\}.
\]
The operator $P$ is an isometry, being a composition of two isometries.
Since $0\notin\spec(P)$, it is invertible; its inverse is again an
isometry, because
\[
  \norm{P^{-1}(y)}=\norm{P(P^{-1}(y))}=\norm y
  \qquad(y\in E).
\]
Since $X\ne0$, also $E\ne0$, and the identity of the complex unital Banach
algebra $\BL(E)$ has norm one.  Every positive and negative integral
power of $P$ is therefore an isometry, and
\[
  \sup_{n\in\mathbb Z}\norm{P^n}=1.
\]
Thus $P$ is doubly power bounded in the precise sense of R\"onnefarth's
Definition~5.3.  The bilateral Gelfand theorem
\cite[Theorem~5.6]{Ronnefarth1997} now yields $P=I$.

We have proved \eqref{eq:operator-quadratic} first on the complexification
of the completion.  Restricting successively to $\widehat X$ and to $X$
proves the original real normed-space statement.
\end{proof}

Combining Proposition~\ref{prop:quotient-isometries} with
Theorem~\ref{thm:complementary-isometries} gives
\begin{equation}\label{eq:quotient-product}
  UV=VU=I_X.
\end{equation}
Here commutation is automatic because $V=I-U$.

\section{Lifting the quotient identity}

We emphasize the operator convention.  Juxtaposition of operators denotes
composition, which is associative, whereas multiplication in $A$ remains
nonassociative.  Thus
\begin{equation}\label{eq:operator-parentheses}
  L_eR_e(x)=e(xe),
  \qquad
  R_eL_e(x)=(ex)e.
\end{equation}
Neither expression is replaced by $(e^2)x$ or $x(e^2)$.

\begin{lemma}[Unipotent isometry]\label{lem:unipotent-isometry}
Let $Y$ be a real or complex normed space and $N\in\BL(Y)$ satisfy
$N^2=0$.  If $I+N$ is an isometry, then $N=0$.
\end{lemma}

\begin{proof}
For every integer $k\ge1$, operator algebra gives
$(I+N)^k=I+kN$.  Hence
\[
  \norm{x+kN(x)}=\norm{x}
  \qquad(x\in Y).
\]
Consequently,
\[
  k\norm{N(x)}=\norm{(x+kN(x))-x}
  \le\norm{x+kN(x)}+\norm x=2\norm x.
\]
Dividing by $k$ and letting $k\to\infty$ gives $N(x)=0$ for every $x$.
\end{proof}

\begin{theorem}[Rigidity at an idempotent]
\label{thm:idempotent-rigidity}
For every nonzero idempotent $e$ in $A$,
\begin{equation}\label{eq:LR-RL}
  L_eR_e=R_eL_e=I_A.
\end{equation}
In particular, $L_e$ and $R_e$ are surjective isometries and $e$ is a
flexible element: $(ex)e=e(xe)$ for every $x\in A$.
\end{theorem}

\begin{proof}
The quotient identity \eqref{eq:quotient-product} says that
\[
  N:=L_eR_e-I_A
\]
has range contained in $\cl(e)$.  On $\cl(e)$,
Proposition~\ref{prop:commutant-involutive} gives $L_eR_e=I_A$.  Therefore
$N$ vanishes on its range and $N^2=0$.  The operator $L_eR_e=I_A+N$ is an
isometry, because both $L_e$ and $R_e$ are isometries.  Lemma
\ref{lem:unipotent-isometry} gives $N=0$, so $L_eR_e=I_A$.

Associativity is now used only for composition of linear operators:
\[
  L_e(R_eL_e-I_A)
  =(L_eR_e)L_e-L_e=0.
\]
The map $L_e$ is injective, hence $R_eL_e=I_A$.  Formula
\eqref{eq:operator-parentheses} then gives flexibility of $e$.
\end{proof}

\section{The unital isotope and the main theorem}

The preceding result supplies exactly the surjectivity that is unavailable
for a general infinite-dimensional absolute-valued algebra.

\begin{proposition}[Unitalization]\label{prop:unital-isotope}
Let $e$ be a nonzero idempotent.  Define a new bilinear product on the
underlying normed vector space of $A$ by
\begin{equation}\label{eq:isotope}
  x\circ y=(ex)(ye).
\end{equation}
Then $(A,\circ,\norm\cdot)$ is an absolute-valued real algebra with
two-sided unit $e$.
\end{proposition}

\begin{proof}
Bilinearity is clear.  Theorem~\ref{thm:idempotent-rigidity} and the
displayed parenthesizations give
\[
  e\circ y=(ee)(ye)=e(ye)=L_eR_e(y)=y,
\]
and
\[
  x\circ e=(ex)(ee)=(ex)e=R_eL_e(x)=x.
\]
Finally,
\[
  \norm{x\circ y}
  =\norm{ex}\norm{ye}
  =\norm x\norm y,
\]
because $\norm e=1$.  No claim that the isotope remains TPA is made or
needed.
\end{proof}

\begin{proof}[Proof of Theorem~\ref{thm:main}]
If the real Hamel dimension of $A$ is one, the conclusion is
immediate.  Otherwise $A$ contains a two-dimensional subspace, so
Proposition~\ref{prop:idempotent-exists} supplies a nonzero idempotent $e$.
By Proposition~\ref{prop:unital-isotope}, the same normed vector space,
with the product \eqref{eq:isotope}, is a unital absolute-valued real
algebra.  Urbanik--Wright's classification
\cite[Theorem~1]{UrbanikWright1960} gives an algebra isomorphism with one of
\[
  \R,\qquad \C,\qquad \Hh,\qquad \Oo.
\]
Changing the multiplication did not change the underlying real vector
space.  Hence $\dim_{\R}A\in\{1,2,4,8\}$.
\end{proof}

Theorem~\ref{thm:main} removes the extra geometric hypothesis from the
classification in \cite[Theorem~2.8.82]{CabreraRodriguez2014}; see also
\cite[Theorem~4.9]{ChandidRochdi2008} and \cite{ElMallah1987}.
Indeed, the unital isotope identifies the given norm with a Euclidean
norm, so a TPA algebra is a pre-Hilbert space.  We obtain the following
classification for the original multiplication.  Recall that an algebra
is \emph{flexible} if $(xy)x=x(yx)$ for all $x,y$.

\begin{theorem}[Classification of third-power associative algebras]
\label{cor:eight-classes}
For an absolute-valued real algebra $A$, the following conditions
are equivalent:
\begin{enumerate}[label=\textup{(\roman*)},leftmargin=2.4em]
  \item $A$ is flexible.
  \item The given norm makes $A$ a pre-Hilbert space, and $A$ is
  third-power associative.
  \item $A$ is third-power associative.
  \item $A$ is isomorphic to one of
\[
  \R,\quad \C,\quad \overset{*}{\C},\quad
  \Hh,\quad \overset{*}{\Hh},\quad
  \Oo,\quad \overset{*}{\Oo},\quad \mathbb{P}.
\]
\end{enumerate}
Here $\overset{*}{D}$ denotes the para-Hurwitz algebra on $D$ with product
$x * y=\bar x\,\bar y$, and $\mathbb{P}$ denotes the compact real Okubo
algebra, historically called the pseudo-octonion algebra.
\end{theorem}

\section{Formal verification and reproducibility}

A supplementary Lean~4 formalization \cite{deMouraUllrich2021}, using
Mathlib \cite{Mathlib2020}, proves finite-dimensionality and
$\operatorname{rank}_{\R}A\le8$ under exactly the norm and TPA identities
for an explicit bilinear product.  It assumes neither associativity,
a unit, completeness, nor nontriviality.  It follows the same main steps,
using maximum modulus in the spectral localization and an orthogonal-frame
argument for the final rank bound.  The exact dimension list and
Theorem~\ref{cor:eight-classes} remain bibliographic consequences, outside
the formal certificate.

The unchanged source snapshot of 5 September 2026 uses Lean~4.32.2 and
Mathlib~4.32.2 (commit \texttt{905b958}).  Its verification script checks
all modules and rejects proof holes and local axioms.  The dependency
report for \texttt{AVATPA.mainStatement} contains only the standard
principles \texttt{propext}, \texttt{Classical.choice}, and
\texttt{Quot.sound}.  Full reproduction instructions and source checksums
are included with the supplement.

\section*{Acknowledgements}

The author thanks Miguel Cabrera Garc\'ia for his careful reading of the
manuscript and for valuable suggestions concerning the proofs, historical
context, and presentation.

\section*{Data and code availability}

The LaTeX source, bibliography, and verification instructions are supplied
with this manuscript.  The complete Lean project is supplied as the
supplementary archive \texttt{ava-tpa-lean-2026-09-05.tar.gz}.  The package
manifest identifies this archive and the article, and the archive contains
a separate manifest of its source files.  Together with the pinned
dependencies, these identify the formal certificate independently of later
revisions to the article.

\section*{Declaration of generative AI and AI-assisted technologies in the
manuscript preparation process}

During the preparation of this work the author used AI-assisted tools only
for bibliographic searches and for checking the manuscript.  After using
these tools, the author reviewed and edited the content as needed and takes
full responsibility for the content of the published article.

\bibliographystyle{amsplain}
\bibliography{references_revisado}

\end{document}